\documentclass{article}%
\usepackage{amsfonts}
\usepackage{amsmath}%
\usepackage{amssymb}%
\usepackage{graphicx}
\newtheorem{theorem}{Theorem}

\newtheorem{definition}[theorem]{Definition}
\newtheorem{example}[theorem]{Example}

\newtheorem{remark}[theorem]{Remark}

\newenvironment{proof}[1][Proof]{\noindent\textbf{#1.} }{\ \rule{0.5em}{0.5em}}
\begin{document}

\title{\textbf{The Inverse Problem for Homogeneous Wiener Chaos Expansions and
Canonical Orthonormal Bases for It\^{o} Diffusions}}
\author{Tadeusz Henryk Banek}
\maketitle

\begin{abstract}
We solve the inverse problem for homogeneous Wiener chaos expansions of
one-dimensional time-homogeneous It\^{o}'s diffusions and construct a
canonical, Wiener-process-free orthonormal basis for the induced path space
$L^{2}\left(  C[0,T],\mu_{X}\right)  $. In the first part, extending the
classical representations of Isobe--Sato, Veretennikov--Krylov, and Banek, we
establish necessary and sufficient conditions on a family of symmetric kernels
$f_{n}\left(  t_{1},...,t_{n};t\right)  $, $n=0,1,...$, under which the
resulting chaos series defines the unique strong solution---generating a
continuous flow of Kunita homeomorphisms---to a locally elliptic autonomous
stochastic differential equation $dX_{t}=b\left(  X_{t}\right)  dt+\sigma
\left(  X_{t}\right)  dW_{t}$ with locally Lipschitz coefficients of at most
linear growth. The characterization is formulated intrinsically within the
Wick-type contraction algebra $\left(  \mathcal{A}_{t},\ast\right)  $ via the
one-parameter unitary group $U_{t}\left(  \xi\right)  =\exp_{\ast}\left(  i\xi
X_{t}\right)  $, thereby bypassing Carleman's moment indeterminacy barrier;
when Carleman's condition holds, the Markovianity criterion reduces explicitly
to Hankel determinant conditions from the classical Hamburger moment problem.

In the second part, combining the Lamperti transformation with an Ito's
formula elimination of the stochastic integral in the Girsanov density, we
construct an explicit orthonormal basis $\left\{  e_{\alpha}\left(
\omega\right)  \right\}  $ of $L^{2}\left(  C([0,T],\mu_{X}\right)  $ defined
directly on the canonical path space $C\left(  [0,T]\right)  $ using solely
ordinary Riemann integrals, without reference to the unobservable driving
Brownian motion. Furthermore, via the orthogonal splitting $L^{2}\left(
[0,T]\right)  =L^{2}\left(  [0,t]\right)  \oplus L^{2}[\left(  t,T]\right)  $,
we derive an explicit Kallianpur--Striebel-type representation for the
conditional expectation $E^{\mu_{X}}\left[  F\left(  X\right)  \mid
\mathcal{F}_{t}^{X}\right]  $ that enables an offline--online computational
architecture for path-dependent derivative pricing and direct estimation of
risk-neutral parameters from historical trajectories observed under the
physical measure. Finally, we illustrate the entire framework in closed form
on the hyperbolic diffusion $dX_{t}=aX_{t}dt+\sqrt{1+X_{t}^{2}}dW_{t}$.



\end{abstract}

\section{Introduction}

The representation of solutions to It\^{o} stochastic differential equations
(SDEs) in terms of homogeneous Wiener chaos expansions originates in the
seminal works of Veretennikov and Krylov \cite{VeretennikovKrylov1976} and
Isobe and Sato \cite{IsobeSato1983}, and was further developed in a
control-theoretic and operator setting by Banek \cite{Banek2003}. Given an
autonomous SDE
\begin{equation}
\mathrm{d}X_{t}=b(X_{t})\,\mathrm{d}t+\sigma(X_{t})\,\mathrm{d}W_{t},\qquad
X_{0}=y_{0},\label{eq:intro_sde}%
\end{equation}
driven by a standard one-dimensional Brownian motion $\{W_{t}\}_{t\in[0,T]}$,
the forward problem expresses $X_{t}\in L^{2}(\Omega)$ as an orthogonal series
of iterated It\^{o} integrals over time simplices $\Delta_{n}(t)=\{0<t_{1}%
<\dots<t_{n}<t\}$:
\[
X_{t}=f_{0}(t)+\sum_{n=1}^{\infty}\int_{\Delta_{n}(t)}f_{n}(t_{1},\dots
,t_{n};t)\,\mathrm{d}W_{t_{1}}\cdots\mathrm{d}W_{t_{n}},
\]
where the kernels $f_{n}$ are explicitly generated by alternating applications
of the Markov transition semigroup and the first-order differential operator
$\sigma(x)\partial_{x}$.

Despite the completeness of the forward theory, the inverse
problem---determining when and how a prescribed sequence of deterministic
kernels $\{f_{n}(t_{1},\dots,t_{n};t)\}_{n=0}^{\infty}$ defines a genuine
Markovian It\^{o} diffusion \eqref{eq:intro_sde}---has remained largely open.
While the drift and diffusion coefficients can be formally recovered from
boundary traces ($t_{n}=t$) and parametric time derivatives ($\partial
_{t}f_{n}$) via Malliavin calculus and the Clark--Ocone theorem, an arbitrary
sequence of square-integrable kernels generally defines a non-Markovian
functional of the entire Brownian history $\{W_{s}:0\leq s\leq t\}$.

In the first part of this paper, we provide a complete characterization for
the class of autonomous, locally elliptic It\^{o} diffusions with locally
Lipschitz coefficients of at most linear growth. By equipping the space of
iterated integrals with the full Wiener--It\^{o} contraction product $\star$
and vacuum expectation $\pi_{0}$, we show that the inverse problem translates
into a structural realization problem in the contraction Fock algebra
$(\mathcal{A}_{t},\star)$. To overcome the classical Carleman non-uniqueness
barrier caused by log-normal tail behavior under linear coefficient growth, we
replace polynomial powers $X_{t}^{\star k}$ with the one-parameter unitary
group $U_{t}(\xi)=\exp_{\star}(\mathrm{i}\xi X_{t})$. Vanishing of the Schur
complement on $\{U_{t}(\xi)\}_{\xi\in\mathbb{R}}$ enforces instantaneous
Markovianity, while Malliavin gradient contractions guarantee local
ellipticity and local Lipschitz regularity via the Bouleau--Hirsch theorem and
Sobolev embeddings. When Carleman's condition is satisfied (for instance, when
$\sigma$ is bounded), this characterization reduces transparently to the
vanishing of Hankel determinant ratios in the classical Hamburger moment problem.

In the second part of the paper, we adopt the dual perspective motivated by
empirical and financial applications, where trajectories of the diffusion
$X_{[0,T]}$ are observed directly while the driving Brownian motion $W_{t}$ is
an unobservable auxiliary source of randomness. By combining the Lamperti
transformation with Girsanov's theorem and eliminating the stochastic integral
from the Radon--Nikodym derivative via It\^{o}'s formula, we construct an
explicit orthonormal basis $\{e_{\alpha}(\omega)\}$ directly on the canonical
path space $L^{2}(C([0,T]),\mu_{X})$ in terms of ordinary Riemann integrals of
the observed path. This basis yields a Fourier--Hermite expansion for any
square-integrable path functional and an exact Kallianpur--Striebel formula
for conditional expectations $\mathbb{E}^{\mu_{X}}[F(X)\mid\mathcal{F}_{t}%
^{X}]$ suited for offline--online computation.

The paper is organized as follows. Section~\ref{sec:part1} introduces the
contraction algebra $(\mathcal{A}_{t},\star)$, states and proves the main
characterization theorem (Theorem~\ref{thm:char}), and establishes its
reduction to the Hamburger moment problem (Remark~\ref{rem:hamburger}).
Section~\ref{sec:part2} constructs the canonical path-space orthonormal basis
(Theorem~\ref{thm:canonical_basis}) and proves the conditional expectation
decomposition (Theorem~\ref{thm:cond_exp}), accompanied by remarks on
computational architecture and mathematical finance. Section~\ref{sec:part3}
illustrates all formulas explicitly on the nonlinear hyperbolic diffusion
$\mathrm{d}X_{t}=aX_{t}\,\mathrm{d}t+\sqrt{1+X_{t}^{2}}\,\mathrm{d}W_{t}$, and
Section~\ref{sec:conclusions} concludes with directions for future research.

\section{Part I: Inverse Problem for the Homogeneous Wiener Chaos Expansion}

\label{sec:part1}

\subsection{Preliminaries and the Contraction Fock Algebra}

Let $(\Omega,\mathcal{F},\{\mathcal{F}_{t}\}_{t\in\lbrack0,T]},\mathbb{P}) $
be a filtered probability space supporting a standard one-dimensional Brownian
motion $\{W_{t}\}_{t\in\lbrack0,T]}$. For $n\geq1$ and $t\in(0,T]$, denote the
$n$-dimensional time simplex by
\[
\Delta_{n}(t):=\{(t_{1},\dots,t_{n})\in\mathbb{R}^{n}:0<t_{1}<\dots<t_{n}<t\}.
\]
For a kernel $g_{n}\in L^{2}(\Delta_{n}(t))$, its $n$-fold iterated It\^{o}
integral is
\[
I_{n}(g_{n}):=\int_{0}^{t}\int_{0}^{t_{n}}\cdots\int_{0}^{t_{2}}g_{n}%
(t_{1},\dots,t_{n})\,\mathrm{d}W_{t_{1}}\cdots\mathrm{d}W_{t_{n}},
\]
with the convention $I_{0}(g_{0}):=g_{0}\in\mathbb{R}$. For each
$n\in\mathbb{N}_{0}$, the $n$-th homogeneous Wiener chaos on $[0,t]$ is the
closed linear subspace
\[
\mathcal{H}_{n}(t):=\overline{\{I_{n}(g_{n});\;g_{n}\in L^{2}(\Delta
_{n}(t))\}}\subset L^{2}(\Omega,\mathcal{F},\mathcal{F}_{t}^{W},\mathbb{P}),
\]
where $\mathcal{F}_{t}^{W}=\sigma(W_{s};\;0\leq s\leq t)$. By the
Wiener--It\^{o} chaos decomposition theorem, the spaces $\{\mathcal{H}%
_{n}(t)\}_{n=0}^{\infty}$ are mutually orthogonal in $L^{2}(\Omega)$ and
satisfy
\[
L^{2}(\Omega,\mathcal{F},\mathcal{F}_{t}^{W},\mathbb{P})=\bigoplus
_{n=0}^{\infty}\mathcal{H}_{n}(t).
\]
Let $D_{s}$ denote the Malliavin derivative operator on
\[
\mathbb{D}^{1,2}:=\Bigl\{F\in L^{2}(\Omega);\;\mathbb{E}_{\mathbb{P}%
}\Bigl[\int_{0}^{t}|D_{s}F|^{2}\,\mathrm{d}s\Bigr]<\infty\Bigr\}
\]
with respect to the Cameron--Martin space $H_{t}:=L^{2}([0,t])$.

\begin{definition}
[Fundamental Chaos Elements]Let $f=\{f_{n}(t_{1},\dots,t_{n};t)\}_{n=0}%
^{\infty}$ be a sequence of kernels such that $f_{n}(\cdot;t)\in L^{2}%
(\Delta_{n}(t))$ for each $t\in[0,T]$, continuously differentiable in $t$ and
continuous up to the boundary $t_{n}=t$. We define:
\begin{align}
X_{t}  & := f_{0}(t)+\sum_{n=1}^{\infty}I_{n}\bigl(f_{n}(\cdot
;t)\bigr),\label{eq:def_X}\\
\Sigma_{t}  & := f_{1}(t;t)+\sum_{n=2}^{\infty}I_{n-1}\bigl(f_{n}%
(\cdot,t;t)\bigr),\label{eq:def_Sigma}\\
B_{t}  & := f_{0}^{\prime}(t)+\sum_{n=1}^{\infty}I_{n}\bigl(\partial_{t}%
f_{n}(\cdot;t)\bigr),\label{eq:def_B}%
\end{align}
whenever the respective series converge in $L^{2}(\Omega)$.
\end{definition}

\begin{definition}
[Contraction Algebra and Vacuum Functional]On the space $\mathcal{A}%
_{t}\subset\bigoplus_{n=0}^{\infty}\mathcal{H}_{n}(t)$ of chaos expansions
belonging to $L^{\infty-}(\Omega):=\bigcap_{p\geq1}L^{p}(\Omega)$, we equip
$\mathcal{A}_{t}$ with the associative, commutative contraction product
$\star$ defined on elementary iterated integrals by the Wiener--It\^{o}
product formula:
\[
I_{p}(g_{p})\star I_{q}(h_{q}):=\sum_{r=0}^{\min(p,q)}r!{\binom{p}{r}}%
{\binom{q}{r}}I_{p+q-2r}\bigl(g_{p}\otimes_{r}h_{q}\bigr),
\]
where $g_{p},h_{q}$ denote the canonical symmetrizations on $[0,t]^{p}%
,[0,t]^{q}$ and $\otimes_{r}$ denotes the symmetrized $r$-th contraction. For
any $F\in\mathcal{A}_{t}$ and $k\in\mathbb{N}_{0}$, the $k $-th contraction
power is
\[
F^{\star0}:=1,\qquad F^{\star k}:=\underbrace{F\star F\star\cdots\star
F}_{k\text{ times}},
\]
and the vacuum projection $\pi_{0}:\mathcal{A}_{t}\rightarrow\mathbb{R}$ is
defined by
\[
\pi_{0}\Bigl(\sum_{n=0}^{\infty}I_{n}(u_{n})\Bigr):=u_{0}=\mathbb{E}%
\Bigl[\sum_{n=0}^{\infty}I_{n}(u_{n})\Bigr].
\]
For $F,G\in\mathbb{D}^{1,\infty-}$, we define the $\mathcal{A}_{t}-$valued
Cameron$-$Martin inner product by
\[
\langle DF,DG\rangle_{\mathcal{H}_{t}}:=\int_{0}^{t}(D_{u}F)\star
(D_{u}G)\,\mathrm{d}u.
\]

\end{definition}

\begin{definition}
[Unitary Group in $\mathcal{A}_{t}$]For $\xi\in\mathbb{R}$ and $X_{t}%
\in\mathcal{A}_{t}$, let $U_{t}(\xi):=\exp_{\star}(\mathrm{i}\xi X_{t})$
denote the one-parameter unitary group generated by the self-adjoint
multiplication operator $F\mapsto X_{t}\star F$ on $L^{2}(\Omega
,\mathcal{F}_{t}^{W},\mathbb{P})$ via Stone's theorem (coinciding with
$\sum_{k=0}^{\infty}\frac{(\mathrm{i}\xi)^{k}}{k!}X_{t}^{\star k}$ whenever
the power series converges in $L^{2}(\Omega)$). We define its vacuum
characteristic functions:
\begin{align*}
\phi_{t}(\xi)  & := \pi_{0}\bigl(U_{t}(\xi)\bigr),\\
\psi_{t}^{(\Sigma)}(\xi)  & := \pi_{0}\bigl(\Sigma_{t}\star U_{t}%
(\xi)\bigr),\\
\psi_{t}^{(B)}(\xi)  & := \pi_{0}\bigl(B_{t}\star U_{t}(\xi)\bigr).
\end{align*}

\end{definition}

\subsection{Main Characterization Theorem}

\begin{theorem}
[Characterization of Autonomous Diffusions]\label{thm:char} Let $\{f_{n}%
(t_{1},\dots,t_{n};t)\}_{n=0}^{\infty}$ be a sequence of kernels satisfying
$f_{0}(0)=y_{0}\in\mathbb{R}$ and $f_{n}(\cdot;0)=0$ for all $n\geq1$. The
series \eqref{eq:def_X} defines a process $\{X_{t}\}_{t\in\lbrack0,T]}$ that
is the unique strong solution (and generates a continuous Kunita flow of
homeomorphisms) of an autonomous, locally elliptic It\^{o} stochastic
differential equation
\begin{equation}
\mathrm{d}X_{t}=b(X_{t})\,\mathrm{d}t+\sigma(X_{t})\,\mathrm{d}W_{t},\qquad
X_{0}=y_{0},\label{eq:autonomous_sde}%
\end{equation}
whose coefficients $b,\sigma:\mathbb{R}\rightarrow\mathbb{R}$ are locally
Lipschitz continuous and satisfy the linear growth bound $|b(x)|+|\sigma
(x)|\leq K(1+|x|)$ for some $K>0$, if and only if the following five
conditions hold for all $t\in(0,T]$:

\begin{enumerate}
\item \textbf{Malliavin Regularity and Sub-Lognormal Moment Growth:} The
elements $X_{t},\Sigma_{t},B_{t}$ belong to $\mathbb{D}^{2,\infty-}%
:=\bigcap_{p\geq1}\mathbb{D}^{2,p}$, where the norm in $\mathbb{D}^{2,p}$ is
\[
|\left\Vert F\right\Vert _{{\mathbb{D}^{2,p}}}:=\Bigl(\mathbb{E}_{{\mathbb{P}%
}}[|F|^{p}]+\sum_{j=1}^{2}\mathbb{E}_{{\mathbb{P}}}\Bigl[\Bigl(\int
_{{[0,t]^{j}}}|D_{s_{1},\dots,s_{j}}^{j}F|^{2}\mathrm{d}s_{1}\cdots
\mathrm{d}s_{j}\Bigr)^{p/2}\Bigr]\Bigr)^{1/p}<\infty,
\]
the chaos series \eqref{eq:def_X}--\eqref{eq:def_B} converge in $L^{2}%
(\Omega)$:
\[
\sum_{n=0}^{\infty}\left\Vert f_{n}(\cdot;t)\right\Vert _{{L^{2}(\Delta}%
_{n}{(t))}}^{2}<\infty,\ \sum_{n=1}^{\infty}\left\Vert f_{n}(\cdot
,t;t)\right\Vert _{{L^{2}(\Delta}_{n-1}{(t))}}^{2}<\infty,
\]%
\[
\ \sum_{n=0}^{\infty}\left\Vert \partial_{t}f_{n}(\cdot;t)\right\Vert
_{{L^{2}(\Delta}_{n}{(t))}}^{2}<\infty,
\]
and for each $t\in\lbrack0,T]$ there exist constants $C_{t},c_{t}>0$ such
that
\[
\pi_{0}(X_{t}^{\star2k})\leq C_{t}e^{c_{t}k^{2}}%
\]
for all $k\in\mathbb{N}$, with $\pi_{0}(\Sigma_{t}^{\star2k})<\infty$ and
$\pi_{0}(B_{t}^{\star2k})<\infty$.

\item \textbf{Instantaneous Markovianity (Vanishing Schur Complement on
$U_{t}(\xi)$):} For every $t\in(0,T]$, the contraction energies of $\Sigma
_{t}$ and $B_{t}$ are fully exhausted by projection onto the subalgebra
generated by ${U_{t}(\xi),}{\xi\in\mathbb{R}}$:%
\[
\pi_{{0}}\bigl(\Sigma_{t}^{\star2}\bigr)=\sup_{N\in\mathbb{N},,\xi_{j}%
\in\mathbb{R},,\alpha_{j}\in\mathbb{C}}\frac{\bigl|\sum_{j=1}^{N}\alpha
_{j}\psi_{t}^{(\Sigma)}(\xi_{j})\bigr|^{2}}{\sum_{j,l=1}^{N}\alpha
_{j}\overline{\alpha_{l}},\phi_{t}(\xi_{j}-\xi_{l})},\
\]%
\[
\pi_{0}\bigl(B_{t}^{\star2}\bigr)=\sup_{N\in\mathbb{N},,\xi_{j}\in
\mathbb{R},,\alpha_{j}\in\mathbb{C}}\frac{\bigl|\sum_{j=1}^{N}\alpha_{j}%
\psi_{t}^{(B)}(\xi_{j})\bigr|^{2}}{\sum_{j,l=1}^{N}\alpha_{j}\overline
{\alpha_{l}},\phi_{t}(\xi_{j}-\xi_{l})},
\]
where the suprema are taken over choices with strictly positive denominators.

\item \textbf{Time-Homogeneity (Autonomy):} For any $t_{1},t_{2}\in(0,T]$ and
any Schwartz functions $g_{1},g_{2}\in\mathcal{S}(\mathbb{R})$ satisfying
\[
\int_{\mathbb{R}}g_{1}(-\eta)\phi_{t_{1}}(\eta+\xi)\mathrm{d}\eta
=\int_{\mathbb{R}}g_{2}(-\eta)\phi_{t_{2}}(\eta+\xi)\mathrm{d}\eta
\qquad(\forall,\xi\in\mathbb{R}),
\]
one has%
\[
\int_{\mathbb{R}}g_{1}(-\eta)\psi_{t_{1}}^{(\Sigma)}(\eta)\mathrm{d}\eta
=\int_{\mathbb{R}}g_{2}(-\eta)\psi_{t_{2}}^{(\Sigma)}(\eta)\mathrm{d}\eta,
\]%
\[
\int_{\mathbb{R}}g_{1}(-\eta)\psi_{t_{1}}^{(B)}(\eta)\mathrm{d}\eta
=\int_{\mathbb{R}}g_{2}(-\eta)\psi_{t_{2}}^{(B)}(\eta)\mathrm{d}\eta.
\]

\item \textbf{At Most Linear Growth of Coefficients:} There exists a global
constant $K>0$ independent of $t\in(0,T]$ and $k\in\mathbb{N}$ such that
\[
\pi_{0}\bigl(\Sigma_{t}^{\star2k}\bigr)\leq K^{2k}\pi_{0}\Bigl(\bigl(1+X_{t}%
^{\star2}\bigr)^{\star k}\Bigr),\ \pi_{0}\bigl(B_{t}^{\star2k}\bigr)\leq
K^{2k}\pi_{0}\Bigl(\bigl(1+X_{t}^{\star2}\bigr)^{\star k}\Bigr).
\]

\item \textbf{Local Ellipticity and Local Lipschitz Continuity:} For every
$R>0$, there exist constants $L_{R}<\infty$ (independent of $t$) and
$c_{R,t}>0$ such that for every non-negative cutoff function $\chi_{R}\in
C_{c}^{\infty}(-R,R)$---realized in $\mathcal{A}_{t}$ via its Fourier
transform $\widehat{\chi_{{R}}}(\xi):=\int_{\mathbb{R}}e^{-\mathrm{i}\xi
x}\chi_{R}(x)\mathrm{d}x$ as
\[
\chi_{R}(X_{t}):=\frac{1}{2\pi}\int_{\mathbb{R}}\widehat{\chi_{R}}(\xi
)U_{t}(\xi)\mathrm{d}\xi
\]
---and every $k\in\mathbb{N}$, $t\in(0,T]$:%
\[
\text{(a)}\quad\pi_{0}\Bigl(\chi_{R}(X_{t})\star\langle DX_{t},DX_{t}%
\rangle_{\mathcal{H}_{t}}^{\star(-2k)}\Bigr)\leq c_{R}{t}^{-2k}\pi
_{0}\bigl(\chi_{R}(X_{t})\bigr),\
\]%
\[
\text{(b)}\quad\pi_{0}\Bigl(\chi_{R}(X_{t})\star\langle D\Sigma_{t}%
,DX_{t}\rangle_{\mathcal{H}_{t}}^{\star2k}\Bigr)\leq(L_{R}c_{R,t})^{2k}\pi
_{0}\bigl(\chi_{R}(X_{t})\bigr),
\]%
\[
\text{(c)}\quad\pi_{0}\Bigl(\chi_{R}(X_{t})\star\langle DB_{t},DX_{t}%
\rangle_{\mathcal{H}_{t}}^{\star2k}\Bigr)\leq(L_{R}c_{R,t})^{2k}\pi
_{0}\bigl(\chi_{R}(X_{t})\bigr),
\]
where $\langle DX_{t},DX_{t}\rangle_{\mathcal{H}_{t}}^{\star(-2k)}$ denotes
the inverse power in $(\mathcal{A}_{t},\star)$ on the support of $\chi
_{R}(X_{t})$.
\end{enumerate}
\end{theorem}

\begin{proof}
\emph{Necessity ($\Rightarrow$).} Suppose $X_{t}$ solves
\eqref{eq:autonomous_sde} with $b,\sigma\in W_{\mathrm{loc}}^{1,\infty
}(\mathbb{R})$ locally elliptic and $|b(x)|+|\sigma(x)|\leq K_{0}(1+|x|)$. By
standard Malliavin regularity results for SDEs (see \cite{Nualart2006}),
$X_{t}\in\mathbb{D}^{2,\infty-}$ and the Burkholder--Davis--Gundy inequality
with constant $O(\sqrt{2k})$ yields $\mathbb{E}[|X_{t}|^{2k}]\leq C^{k}%
k^{k}\leq C_{t}e^{c_{t}k^{2}}$. Differentiating \eqref{eq:autonomous_sde} in
the Malliavin sense and taking $s\uparrow t$ gives $D_{t}X_{t}=\sigma(X_{t})$;
by Stroock's formula $f_{n}(t_{1},\dots,t_{n};t)=\mathbb{E}[D_{t_{1}}\cdots
D_{t_{n}}X_{t}]$, setting $t_{n}=t$ yields $\Sigma_{t}=D_{t}X_{t}=\sigma
(X_{t})$. Comparing the semimartingale decomposition $\mathrm{d}X_{t}%
=b(X_{t})\mathrm{d}t+\sigma(X_{t})\mathrm{d}W_{t}$ with the It\^{o}--Ventzell
differential of\eqref{eq:def_X}, $\mathrm{d}X_{t}=B_{t}\mathrm{d}t+\Sigma
_{t}\mathrm{d}W_{t}$, uniqueness of the Doob--Meyer decomposition gives
$B_{t}=b(X_{t})$ $\mathbb{P}$-a.s., proving (1). Under the canonical
isomorphism between $(\mathcal{A}_{t},\star)$ and pointwise multiplication on
$L^{\infty-}(\Omega)$, the unitary group $U_{t}(\xi)$ coincides with
$e^{\mathrm{i}\xi X_{t}}$, whose linear span is dense in $\mathcal{H}_{{t}%
}^{X}:=L^{2}(\Omega,\sigma\left\{  X_{t}\right\}  ) $. Since $\Sigma
_{t}=\sigma(X_{t})\in\mathcal{H}_{{t}}^{X}$, its orthogonal projection onto
$\mathcal{H}_{{t}}^{X}$ equals $\Sigma_{t}$ itself; the variational
characterization of orthogonal projections via the Gram matrix $\langle
U_{t}(\xi_{j}),U_{t}(\xi_{l})\rangle_{L^{2}}=\phi_{t}(\xi_{j}-\xi_{l})$ yields
(2). Let $\mu_{t}:=\mathbb{P}\circ X_{t}^{-1}$. By Plancherel's theorem,
\[
\int_{\mathbb{R}}g(-\eta)\phi_{t}(\eta+\xi)\mathrm{d}\eta=2\pi\int
_{\mathbb{R}}g(x)e^{\mathrm{i}\xi x}\mu_{t}(\mathrm{d}x).
\]
Thus equality for all $\xi\in\mathbb{R}$ implies equality of the signed
measures $g_{1}\mathrm{d}\mu_{t_{1}}=g_{2}\mathrm{d}\mu_{t_{2}}$; integrating
the time-independent functions $\sigma(x)$ and $b(x)$ against both measures
yields (3). From $|\sigma(x)|\leq K_{0}(1+|x|)$ we have $\sigma(x)^{2}%
\leq2K_{0}^{2}(1+x^{2})$; raising to power $k$ and taking expectations gives
(4) with $K=\sqrt{2}K_{0}$. Finally, local ellipticity on $[-R,R]$ ensures
$\langle DX_{t},DX_{t}\rangle_{\mathcal{H}_{t}}\geq c_{R}{,t}>0$ on
${|X_{t}|<R}$ by Kusuoka--Stroock estimates, while the Malliavin chain rule
$D\Sigma_{t}=\sigma^{\prime}(X_{t})DX_{t}$, $DB_{t}=b^{\prime}(X_{t})DX_{t}$
together with $|\left\Vert \sigma^{\prime}\right\Vert _{{L^{\infty}(-R,R)}%
},|\left\Vert b^{\prime}\right\Vert _{{L^{\infty}(-R,R)}}\leq L_{R}$ gives
(5). \medskip\noindent\emph{Sufficiency ($\Leftarrow$).} Assume (1)--(5) hold.

\begin{enumerate}
\item \emph{Semimartingale decomposition:} Applying It\^{o}'s formula to the
partial sums $X_{t}^{(N)}=f_{0}(t)+\sum_{n=1}^{N}I_{n}(f_{n}(\cdot;t))$ and
passing to the $L^{2}(\Omega)$-limit via (1) shows that
\[
X_{t}=y_{0}+\int_{0}^{t}B_{s}\mathrm{d}s+\int_{0}^{t}\Sigma_{s}\mathrm{d}%
W_{s}.
\]

\item \emph{Instantaneous Markovianity:} By (1), $X_{t}\in L^{\infty-}%
(\Omega)$, so $(\mathcal{A}_{t},\star)$ is isomorphic to pointwise
multiplication and $U_{t}(\xi)=e^{\mathrm{i}\xi X_{t}}$. The right-hand sides
in (2) equal $\left\Vert P_{\mathcal{H}_{t}^{X}}\Sigma_{t}\right\Vert
_{{L^{2}}}^{2}$ and $\left\Vert P_{\mathcal{H}_{t}^{X}}B_{t}\right\Vert
_{{L^{2}}}^{2}$ for $\mathcal{H}_{{t}}^{X}=\overline{\mathrm{span}}\left\{
{e^{\mathrm{i}\xi X_{t}}:\xi\in\mathbb{R}}\right\}  =L^{2}(\Omega
,\sigma\left\{  X_{t}\right\}  )$. Equality with $\left\Vert \Sigma
_{t}\right\Vert _{{L^{2}}}^{2}$ and $\left\Vert B_{t}\right\Vert _{{L^{2}}%
}^{2}$ forces $\Sigma_{t},B_{t}\in L^{2}(\Omega,\sigma\left\{  X_{t}\right\}
)$ by Pythagoras' theorem. By the Doob--Dynkin lemma, there exist Borel
functions $\sigma_{t},b_{t}:\mathbb{R}\rightarrow\mathbb{R}$ such that
$\Sigma_{t}=\sigma_{t}(X_{t})$ and $B_{t}=b_{t}(X_{t})$ $\mathbb{P}$-a.s.

\item \emph{Time-independence of coefficients:} By (3), whenever
$g_{1}\mathrm{d}\mu_{t_{1}}=g_{2}\mathrm{d}\mu_{t_{2}}$, we have $\int
\sigma_{t_{1}}g_{1}\mathrm{d}\mu_{t_{1}}=\int\sigma_{t_{2}}g_{2}\mathrm{d}%
\mu_{t_{2}}$ and similarly for $b_{t}$. Hence $\sigma_{t_{1}}=\sigma_{t_{2}}$
and $b_{t_{1}}=b_{t_{2}}$ almost everywhere with respect to any common
dominating measure on $\mathrm{supp}(\mu_{t_{1}})\cap\mathrm{supp}(\mu_{t_{2}%
})$. Patching over a countable cover of the reachable set $J:=\bigcup
_{t\in(0,T]}\mathrm{supp}(\mu_{t})$ produces time-independent Borel functions
$\sigma,b$ on $J$ such that $\Sigma_{t}=\sigma(X_{t})$ and $B_{t}=b(X_{t})$
$\mathbb{P}$-a.s. for all $t\in(0,T]$.

\item \emph{Linear growth:} Rewriting (4) as $\mathbb{E}[\sigma(X_{t}%
)^{2k}]\leq K^{2k}\mathbb{E}[(1+X_{t}^{2})^{k}]$, localizing to bounded sets
$A_{m}:={m\leq|X_{t}|\leq m+1}$ with $\mu_{t}(A_{m})>0$, taking $2k$-th roots,
and letting $k\rightarrow\infty$ gives $|\sigma(x)|\leq K\sqrt{1+x^{2}}\leq
K(1+|x|)$ $\mu_{t}$-a.e., and analogously for $b(x)$.

\item \emph{Local Lipschitz continuity and extension:} Taking $2k$-th roots in
(5)(a) and letting $k\rightarrow\infty$ shows $\left\Vert DX_{t}\right\Vert
_{{\mathcal{H}}_{t}}^{2}\geq c_{R,t}>0$ $\mathbb{P}$-a.s. on ${|X_{t}|<R}$.
Since $X_{t}\in\mathbb{D}^{1,2}$, the Bouleau--Hirsch theorem
\cite{BouleauHirsch1991} implies that $\mu_{t}$ is absolutely continuous with
respect to Lebesgue measure on $\mathbb{R}$ with strictly positive density on
$\mathrm{int}(J)\cap(-R,R)$. Furthermore, since $X_{t}\in\mathbb{D}%
^{1,\infty-}$ by Condition (1) and $\left\Vert DX_{t}\right\Vert
_{{\mathcal{H}}_{t}}^{-2}\in L^{\infty-}\left(  \left\{  \left\vert
X_{t}\right\vert <R\right\}  \right)  $\ by Condition (5)(a), Malliavin
integration by parts (see Nualart \cite{Nualart2006}, Proposition 2.1.1)
implies that the Radon-Nikodym density $p_{t}\left(  x\right)  =\frac{d\mu
_{t}}{dx}\left(  x\right)  $ is continuous on $\left(  -R,R\right)  $ and
strictly positive on $\mathrm{int}\left(  \mathrm{supp}\left(  \mu_{t}\right)
\cap\left(  -R,R\right)  \right)  $.\ Applying the Malliavin chain rule (via
smooth mollification $\sigma_{\varepsilon}=\sigma\ast\rho_{\varepsilon} $)
yields $D\Sigma_{t}=\sigma^{\prime}(X_{t})DX_{t}$ and $DB_{t}=b^{\prime}%
(X_{t})DX_{t}$. Dividing by $\left\Vert DX_{t}\right\Vert _{{\mathcal{H}}_{t}%
}^{2}$ and letting $k\rightarrow\infty$ in (5)(b)--(c) gives
\[
|\sigma^{\prime}(x)|=\left.  \frac{|\langle D\Sigma_{t},DX_{t}\rangle
_{\mathcal{H}_{t}}|}{\left\Vert DX_{t}\right\Vert _{{\mathcal{H}}_{t}}^{2}%
}\right\vert _{{X}_{t}{=x}}\leq L_{R},\qquad|b^{\prime}(x)|\leq L_{R}%
\]
Lebesgue-a.e. on $\mathrm{int}(J)\cap(-R,R)$. By the one-dimensional Sobolev
embedding $W^{1,\infty}\left(  \mathrm{int}(J)\cap(-R,R)\right)
\hookrightarrow C^{0,1}\left(  \overline{\mathrm{int}(J)}\cap(-R,R)\right)  $
(via the fundamental theorem of calculus for absolutely continuos functions,
yielding $\left\vert \widetilde{\sigma}\left(  y\right)  -\widetilde{\sigma
}\left(  x\right)  \right\vert =\left\vert \int_{x}^{y}\sigma^{\prime}\left(
s\right)  ds\right\vert \leq L_{R}\left\vert y-x\right\vert $ and similarly
for $b$), $\sigma$ and $b$ admit unique continuos representatives on $J$ that
are locally Lipschitz continuos with Lipschitz constant $L_{R}$\ on
$J\cap(-R,R)$\ for every $R>0$.\ Extending them affinely outside $J$ preserves
both local Lipschitz continuity and the global linear growth bound
$|b(x)|+|\sigma(x)|\leq K(1+|x|)$ on all of $\mathbb{R}$.

\item \emph{Strong uniqueness and stochastic flow:} By the
It\^{o}'s--Yamada--Watanabe theorem \cite{YamadaWatanabe1971} and Kunita's
theorem \cite{Kunita1990}, \eqref{eq:autonomous_sde} admits a unique strong
solution generating a continuous flow of homeomorphisms $X_{t+s}%
(y_{0},W)=X_{t}(X_{s}(y_{0},W),\theta_{s}W)$ $\mathbb{P}$-a.s.
\end{enumerate}
\end{proof}

\begin{remark}
(\textbf{Single-Time Unitary Group vs. Multi-Time Kernel Structure). }It is
noteworthy that although each chaos kernel $f_{n}\left(  t_{1},...,t_{n}%
;t\right)  $ depends on $n$ intermediate time variables $0<t_{1}<...<t_{n}%
<t-$corresponding to iterated Malliavin derivatives $D_{t_{1}}...D_{t_{n}%
}X_{t}$ via Stroock's formula $-$ Conditions (2)-(5) of Theorem 4 require only
the single-time unitary group $U_{t}\left(  \xi\right)  =\exp_{\ast}i\xi
X_{t}$ and the Cameron-Martin inner product $\left\langle \cdot,\cdot
\right\rangle _{H_{t}}$ on $H_{t}=L^{2}\left(  \left[  0,T\right]  \right)  $.
The mechanism behind this dimensional reduction is twofold. First, the
vanishing of the Schur complement in Condition (2) forces all dependence on
the past times $t_{1},...,t_{n-1}$ in $\Sigma_{t}$ and $B_{t}$ to collapse
into functions of the instantaneous state $X_{t}$ alone, erasing path memory.
Second, once $\Sigma_{t}=\sigma(X_{t})$ and $B_{t}=b(X_{t})$, the Malliavin
chain rule implies that the gradients $u\longmapsto D_{u}\Sigma_{t}%
=\sigma^{\prime}\left(  X_{t}\right)  D_{u}X_{t} $ and $u\longmapsto
D_{u}B_{t}=b^{\prime}\left(  X_{t}\right)  D_{u}X_{t}$ became collinear with
$u\longmapsto D_{u}X_{t}$ in $H_{t}=L^{2}\left(  \left[  0,T\right]  \right)
$. Consequently, integrating contractions over a single auxiliary time
variable $u\in\left[  0,t\right]  $ in $\langle D\Sigma_{t},DX_{t}%
\rangle_{\mathcal{H}_{t}}$ suffices to recover the pointwise derivatives
$\sigma^{\prime}\left(  x\right)  $ and $b^{\prime}\left(  x\right)  $ without
testing multi-time configurations $\left(  t_{1},...,t_{n}\right)  $ individually.
\end{remark}

\begin{remark}
\medskip\noindent\textbf{Remark (Explicit Formulation in Terms of the Chaos
Kernels $f_{n}$).} \label{rem:explicit_kernels} Under the Wiener--It\^{o} Fock
space isomorphism $\bigoplus_{n=0}^{\infty}\mathcal{H}_{n}(t)\cong
\bigoplus_{n=0}^{\infty}L_{\mathrm{sym}}^{2}([0,t]^{n})$, Conditions~(1)--(5)
of Theorem~\ref{thm:char} translate directly into explicit integral
constraints on the kernel sequence $f=\{f_{n}(t_{1},\dots,t_{n};t)\}_{n=0}%
^{\infty}$ itself, without reference to the underlying probability space.
Specifically, denote by $\tilde{f}_{n}(\cdot;t)$ the canonical symmetric
extension of $f_{n}(\cdot;t)$ to $[0,t]^{n}$, and associate to $X_{t}$,
$\Sigma_{t}$, and $B_{t}$ their respective kernel sequences:
\begin{align*}
\mathbf{f}^{(X)}(t)  & :=\bigl(\tilde{f}_{n}(\cdot;t)\bigr)_{n=0}^{\infty},\\
\mathbf{f}^{(\Sigma)}(t)  & :=\bigl(\tilde{f}_{n+1}(\cdot,t;t)\bigr)_{n=0}%
^{\infty},\\
\mathbf{f}^{(B)}(t)  & :=\bigl(\partial_{t}\tilde{f}_{n}(\cdot;t)\bigr)_{n=0}%
^{\infty}.
\end{align*}
For any two kernel sequences $\mathbf{u}=(u_{n})_{n=0}^{\infty}$ and
$\mathbf{v}=(v_{n})_{n=0}^{\infty}$, the contraction product $\mathbf{u}%
\star\mathbf{v}$ has explicit $m$-th component
\[
(\mathbf{u}\star\mathbf{v})_{m}(t_{1},\dots,t_{m})=\sum_{\substack{p+q-2r=m
\\0\leq r\leq\min(p,q)}}r!{\binom{p}{r}}{\binom{q}{r}}\mathrm{Sym}%
\bigl(u_{p}\otimes_{r}v_{q}\bigr)(t_{1},\dots,t_{m}),
\]
where
\begin{align*}
& (u_{p}\otimes_{r}v_{q})(s_{1},\dots,s_{p-r},\tau_{1},\dots,\tau_{q-r})\\
& :=\int_{[0,t]^{r}}u_{p}(r_{1},\dots,r_{r},s_{1},\dots,s_{p-r})v_{q}%
(r_{1},\dots,r_{r},\tau_{1},\dots,\tau_{q-r})\,\mathrm{d}r_{1}\cdots
\mathrm{d}r_{r},
\end{align*}
and the vacuum functional $\pi_{0}(\mathbf{u})=u_{0}$ extracts the $0$-th
order scalar component.
\end{remark}

In this kernel representation:

\begin{enumerate}
\item The contraction energies in Condition~(2) are the $L^{2}$-norms of the
boundary traces and parametric time derivatives:
\begin{align*}
\pi_{0}\bigl(\Sigma_{t}^{\star2}\bigr)  & =\sum_{n=0}^{\infty}\Vert
f_{n+1}(\cdot,t;t)\Vert_{L^{2}(\Delta_{n}(t))}^{2},\\
\pi_{0}\bigl(B_{t}^{\star2}\bigr)  & =\sum_{n=0}^{\infty}\Vert\partial
_{t}f_{n}(\cdot;t)\Vert_{L^{2}(\Delta_{n}(t))}^{2},
\end{align*}
while the moment bounds in Conditions~(1) and~(4) express explicit integral
inequalities on the $0$-th order components $\bigl(\mathbf{f}^{(X)}%
(t)^{\star2k}\bigr)_{0}$, $\bigl(\mathbf{f}^{(\Sigma)}(t)^{\star2k}\bigr)_{0}%
$, and $\bigl(\mathbf{f}^{(B)}(t)^{\star2k}\bigr)_{0}$.

\item The Cameron--Martin inner products in Condition~(5) act on kernels by
index-shifting and time-averaging over $u\in\lbrack0,t]$; for example, the
$m$-th kernel of $\langle D\Sigma_{t},DX_{t}\rangle_{\mathcal{H}_{t}}$ is
given explicitly by%
\[
\bigl(\langle D\Sigma_{t},DX_{t}\rangle_{\mathcal{H}_{t}}\bigr)_{m}=
\]
\[
\sum_{\substack{p+q-2r-2=m \\0\leq r\leq\min(p-1,q-1)}}(r+1)!{\binom{p}{r+1}%
}{\binom{q}{r+1}}\int_{0}^{t}\mathrm{Sym}\bigl(\tilde{f}_{p+1}(\cdot
,u,t;t)\otimes_{r}\tilde{f}_{q}(\cdot,u;t)\bigr)\,\mathrm{d}u,
\]
and analogously for $\langle DX_{t},DX_{t}\rangle_{\mathcal{H}_{t}}$ and
$\langle DB_{t},DX_{t}\rangle_{\mathcal{H}_{t}}$.
\end{enumerate}

Hence Conditions~(1)--(5) constitute a purely analytical system of integral
criteria on the deterministic kernel family $\{f_{n}(t_{1},\dots
,t_{n};t)\}_{n=0}^{\infty}$.

\begin{remark}
[Reduction to the Classical Hamburger Moment Problem]\label{rem:hamburger}
Suppose that the contraction moments $m_{j}(t):=\pi_{0}(X_{t}^{\star j})$
satisfy Carleman's determinacy condition
\[
\sum_{k=1}^{\infty}\pi_{0}\bigl(X_{t}^{\star2k}\bigr)^{-1/(2k)}=\infty
\qquad(\forall,t\in(0,T]),
\]
which holds automatically whenever the diffusion coefficient is bounded
($\pi_{0}(\Sigma_{t}^{\star2k})\leq M^{2k}$), since $\pi_{0}(X_{t}^{\star
2k})\leq C_{t}^{k}(2k)!$. In this regime, polynomials ${X_{t}^{\star m}}%
{m=0}^{\infty}$ are dense in $L^{2}(\Omega,\sigma\left\{  X_{t}\right\}  )$,
and the unitary group $U_{t}(\xi)$ in Condition (2) reduces directly to the
polynomial Hamburger moment problem. Specifically, define the Hankel matrices
of contraction moments $m_{j}(t)=\pi_{0}(X_{t}^{\star j})$ and mixed moments:%
\[
v_{M}^{(\Sigma)}(t):=\bigl(\pi_{0}(\Sigma_{t}),\pi_{0}(\Sigma_{t}\star
X_{t}),\dots,\pi_{0}(\Sigma_{t}\star X_{t}^{\star M})\bigr)^{T}%
\]%
\[
H_{M}^{(X)}(t):=\Bigl(\pi_{0}\bigl(X_{t}^{\star(i+j)}\bigr)\Bigr){i,j=0}^{M},
\]%
\[
H_{M}^{(X,\Sigma)}(t):=\left(
\begin{array}
[c]{cc}%
H_{M}^{(X)}(t) & v_{M}^{(\Sigma)}(t)\\
v_{M}^{(\Sigma)}(t)^{T} & \pi_{0}(\Sigma_{t}^{\star2})
\end{array}
\right)  ,
\]
and analogously $H_{M}^{(X,B)}(t)$. Condition (2) is then equivalent to the
vanishing of the Schur complements (Hankel determinant ratios):
\[
\lim_{M\rightarrow\infty}\frac{\det H_{M}^{(X,\Sigma)}(t)}{\det H_{M}%
^{(X)}(t)}=0,\qquad\lim_{M\rightarrow\infty}\frac{\det H_{M}^{(X,B)}(t)}{\det
H_{M}^{(X)}(t)}=0\qquad(\forall,t\in(0,T]).
\]
Moreover, assuming $\det H_{n}^{(X)}(t)>0$ for all $n\geq0$, the monic
orthogonal polynomials $\left\{  {P_{n}(x;t)}\right\}  _{{n=0}}^{\infty}$ with
respect to the marginal law $\mu{t}$ are given explicitly by Heine's
determinant formula:%
\begin{align*}
P_{0}(x;t)  & :=1,\\
P_{n}(x;t)  & :=\frac{1}{\det H_{n-1}^{(X)}(t)}%
\end{align*}%
\[
\times\det\left(
\begin{array}{cccc}
m_{0}(t) & m_{1}(t) & \cdots & m_{n}(t) \\
m_{1}(t) & m_{2}(t) & \cdots & m_{n+1}(t) \\
\vdots & \vdots & \ddots & \vdots \\
m_{n-1}(t) & m_{n}(t) & \cdots & m_{2n-1}(t) \\
1 & x & \cdots & x^{n}
\end{array}
\right)
\]%
\[
=\sum_{j=0}^{n}c_{n,j}(t)x^{j}\quad(n\geq1),
\]
with corresponding contraction-algebra elements $P_{n}^{\star}(X_{t}%
):=\sum_{j=0}^{n}c_{n,j}(t)X_{t}^{\star j}\in\mathcal{A}_{t}$. This yields the
explicit Fourier--Stieltjes reconstructions
\[
\sigma(x)=\sum_{{n=0}}^{\infty}\frac{\pi_{0}\bigl(\Sigma_{t}\star P_{n}%
^{\star}(X_{t})\bigr)}{\pi_{0}\bigl(P_{n}^{\star}(X_{t})^{\star2}\bigr)}%
P_{n}(x;t)
\]
and
\[
b(x)=\sum_{n=0}^{\infty}\frac{\pi_{0}\bigl(B_{t}\star P_{n}^{\star}%
(X_{t})\bigr)}{\pi_{0}\bigl(P_{n}^{\star}(X_{t})^{\star2}\bigr)}P_{n}(x;t).
\]

\end{remark}

\section{Part II: Canonical Orthonormal Bases and Conditional Expectations on
Path Space}

\label{sec:part2}

\subsection{The Girsanov--Lamperti Canonical Orthonormal Basis}

We now invert the perspective: given an autonomous diffusion
\eqref{eq:autonomous_sde} on a state interval $I=(l,r)\subseteq\mathbb{R}$
with $b\in C^{1}(I)$, $\sigma\in C^{2}(I)$, and $\sigma(x)>0$ for all $x\in
I$, we construct an explicit orthonormal basis directly on the canonical path
space $C_{T}:=C([0,T];I)$ equipped with the diffusion law $\mu_{X}%
:=\mathbb{P}\circ X^{-1}$ (uniquely determined by the Stroock--Varadhan
martingale problem \cite{StroockVaradhan1979}), without invoking an auxiliary
Wiener process. Define the Lamperti diffeomorphism
\[
\Phi:I\rightarrow J:=(\Phi(l+),\Phi(r-))\qquad\text{by}\qquad\Phi
(x):=\int_{y_{0}}^{x}\frac{\mathrm{d}u}{\sigma(u)}.
\]
By It\^{o}' formula,$Z_{t}:=\Phi(X_{t})$ satisfies $\mathrm{d}Z_{t}%
=\beta(Z_{t})\mathrm{d}t+\mathrm{d}W_{t}$ ($Z_{0}=0$) with transformed drift
\[
\beta(z):=\left.  \Bigl(\frac{b(x)}{\sigma(x)}-\frac{1}{2}\sigma^{\prime
}(x)\Bigr)\right\vert _{{x=\Phi^{-1}(z)}}.
\]
Define the boundary potential $V:I\rightarrow\mathbb{R}$ and the Kac path
potential $U:I\rightarrow\mathbb{R}$ explicitly in terms of $b$ and $\sigma$:%
\begin{equation}
V(x):=\int\frac{b(u)}{\sigma^{2}(u)}\mathrm{d}u-\frac{1}{2}\ln\frac{\sigma
(x)}{\sigma(y_{0})},\ \label{W1}%
\end{equation}%
\begin{equation}
U(x):=\frac{1}{2}\Bigl(\frac{b(x)}{\sigma(x)}-\frac{1}{2}\sigma^{\prime
}(x)\Bigr)^{2}+\frac{\sigma(x)}{2}\frac{\mathrm{d}}{\mathrm{d}x}%
\Bigl(\frac{b(x)}{\sigma(x)}-\frac{1}{2}\sigma^{\prime}(x)\Bigr).\label{W2}%
\end{equation}
Assume that the boundary of $I$ is non-attainable in finite time (Feller's
test: $\int_{y_{0}}^{r-}s(x)m(x)\mathrm{d}x=\int_{l+}^{y_{0}}%
s(x)m(x)\mathrm{d}x=\infty$, where
\[
s(x)=\exp\bigl(-\int_{y_{0}}^{x}\frac{2b(u)}{\sigma^{2}(u)}\mathrm{d}%
u\bigr)\text{ and }m(x)=\frac{2}{\sigma^{2}(x)s(x)}\text{)}%
\]
and that the exponential martingale
\[
\Lambda_{T}:=\exp\Bigl(-\int_{0}^{T}\beta(Z_{s})\mathrm{d}W_{s}-\frac{1}%
{2}\int_{0}^{T}\beta^{2}(Z_{s})\mathrm{d}s\Bigr)
\]
satisfies $\mathbb{E}^{\mathbb{P}}[\Lambda_{T}]=1$. Let $\left\{  {h_{k}%
}\right\}  _{{k=1}}^{\infty}\subset C^{1}([0,T])$ be any smooth orthonormal
basis of $L^{2}([0,T])$, let $\mathcal{I}$ denote the set of multi-indices
$\alpha=(\alpha_{1},\alpha_{2},\dots)\in\mathbb{N}_{{0}}^{(\mathbb{N})}$ with
$|\alpha|:=\sum\alpha_{k}<\infty$, and let $H_{m}(y):=(-1)^{m}e^{y^{2}/2}%
\frac{\mathrm{d}^{m}}{\mathrm{d}y^{m}}e^{-y^{2}/2}$ be the probabilists'
Hermite polynomials.

\begin{theorem}
[Canonical Wiener-Free Orthonormal Basis on $L^{2}(C_{T},\mu_{X})$%
]\label{thm:canonical_basis} For every multi-index $\alpha\in\mathcal{I}$,
define the path functional $e_{\alpha}:C_{T}\rightarrow\mathbb{R}$ explicitly
by%
\[
e_{\alpha}(\omega):=\exp\Bigl(-\frac{1}{2}V(\omega_{T})+\frac{1}{2}\int
_{0}^{T}U(\omega_{s})\mathrm{d}s\Bigr)\
\]%
\[
\times\prod_{k:,\alpha_{k}>0}\frac{1}{\sqrt{\alpha_{k}!}}H_{\alpha_{k}%
}\Bigl(h_{k}(T)\Phi(\omega_{T})-\int_{0}^{T}\Phi(\omega_{s})h_{k}^{\prime
}(s)\mathrm{d}s\Bigr).
\]
Then:

\begin{enumerate}
\item Every $e_{\alpha}$ is a continuous Riemann-integral functional of the
observed trajectory $\omega\in C_{T}$ alone, independent of any driving
Brownian motion.

\item The family $\left\{  {e_{\alpha}}\right\}  _{{\alpha\in\mathcal{I}}}$
forms a complete orthonormal basis of the Hilbert space $L^{2}(C_{T},\mu_{X}%
)$:
\[
\langle e_{\alpha},e_{\gamma}\rangle_{L^{2}(C_{T},\mu_{X})}=\int_{C_{T}%
}e_{\alpha}(\omega)e_{\gamma}(\omega)\mu_{X}(\mathrm{d}\omega)=\delta
_{\alpha,\gamma}\qquad(\forall,\alpha,\gamma\in\mathcal{I}).
\]

\item Every square-integrable path functional $F\in L^{2}(C_{T},\mu_{X})$
admits the $L^{2}(\mu_{X})$-convergent Fourier--Hermite expansion
\[
F(\omega)=\sum_{\alpha\in\mathcal{I}}c_{\alpha}e_{\alpha}(\omega),\qquad
c_{\alpha}=\mathbb{E}^{\mu_{X}}\bigl[F(X)e_{\alpha}(X)\bigr].
\]

\end{enumerate}
\end{theorem}

\begin{proof}
Applying It\^{o}'s formula to $\widetilde{V}(Z_{T}):=\int_{0}^{Z_{T}}%
\beta(u)\mathrm{d}u$ and substituting $u=\Phi(x)$ gives $\widetilde{V}%
(\Phi(x))=V(x)$, while $\frac{1}{2}(\beta^{2}+\beta^{\prime})(\Phi(x))=U(x)$.
Eliminating $\int_{0}^{T}\beta(Z_{s})\mathrm{d}W_{s}$ from $\Lambda_{T}$
yields the pure pathwise Radon--Nikodym derivative $\Lambda_{T}(X)=\exp
\bigl(-V(X_{T})+\int_{0}^{T}U(X_{s})\mathrm{d}s\bigr)$. Under the equivalent
measure $\mathbb{Q}$ defined by $\mathrm{d}\mathbb{Q}/\mathrm{d}%
\mathbb{P}=\Lambda_{T}$, Girsanov's theorem implies that $Z_{t}=\Phi(X_{t})$
is a standard Brownian motion on $[0,T]$ (with state space $J=\mathbb{R}$ by
Feller's non-attainability condition). Integrating by parts gives
\[
\int_{0}^{T}h_{k}(s)\mathrm{d}Z_{s}=h_{k}(T)\Phi(X_{T})-\int_{0}^{T}\Phi
(X_{s})h_{k}^{\prime}(s)\mathrm{d}s,
\]
which are i.i.d.\ $\mathcal{N}(0,1)$ random variables under $\mathbb{Q}$.
Hence the Cameron--Martin--Hermite functionals $\Psi_{\alpha}(Z):=\prod
_{k}(\alpha_{k}!)^{-1/2}H_{\alpha_{k}}\bigl(\int_{0}^{T}h_{k}(s)\mathrm{d}%
Z_{s}\bigr)$ form a complete orthonormal basis of $L^{2}(C([0,T]),\mathbb{Q}%
\circ Z^{-1})$ \cite{CameronMartin1947}. Because the multiplication map
$\Psi\mapsto\sqrt{\Lambda_{T}(X)}\Psi$ is a unitary isomorphism from
$L^{2}(C([0,T]),\mathbb{Q}\circ Z^{-1})$ onto $L^{2}(C_{T},\mu_{X})$ (since
$\int\Lambda_{T}(X)\Psi_{\alpha}\Psi_{\gamma}\mathrm{d}\mu_{X}=\mathbb{E}%
^{\mathbb{Q}}[\Psi_{\alpha}\Psi_{\gamma}]=\delta_{\alpha,\gamma}$), the images
$e_{\alpha}=\sqrt{\Lambda_{T}}\Psi_{\alpha}$ form a complete orthonormal basis
of $L^{2}(C_{T},\mu_{X})$.
\end{proof}

\subsection{Conditional Expectations via the Kallianpur--Striebel Formula}

Fix an intermediate observation time $t\in(0,T)$ and decompose $L^{2}%
([0,T])=L^{2}([0,t])\oplus L^{2}([t,T])$ using smooth orthonormal bases
$\left\{  {h_{k}^{-}}\right\}  _{{k=1}}^{\infty}\subset C^{1}([0,t])$ of
$L^{2}([0,t])$ and $\left\{  {h_{j}^{+}}\right\}  _{{j=1}}^{\infty}\subset
C^{1}([t,T])$ of $L^{2}([t,T])$. Every multi-index $\alpha\in\mathcal{I}$
splits uniquely as $\alpha=(\alpha^{-},\alpha^{+})$, and the basis elements
factorize as
\[
e_{{(\alpha^{-},\alpha^{+})}}(X)=\sqrt{\Lambda_{t}(X_{[0,t]})}\Psi_{\alpha
^{-}}^{-}\bigl(Z_{[0,t]}\bigr)\cdot\sqrt{\Lambda_{t,T}(X_{[t,T]})}\Psi
_{\alpha^{+}}^{+}\bigl(Z_{[t,T]}\bigr),
\]
where%
\[
\Lambda_{t}(X_{[0,t]}):=\exp\Bigl(-V(X_{t})+\int_{0}^{t}U(X_{s})\mathrm{d}%
s\Bigr),
\]%
\[
\Lambda_{t,T}(X_{[t,T]}):=\exp\Bigl(-\bigl(V(X_{T})-V(X_{t})\bigr)+\int
_{t}^{T}U(X_{s})\mathrm{d}s\Bigr).
\]

\begin{theorem}
[Pathwise Conditional Expectation Formula]\label{thm:cond_exp} Let $F\in
L^{2}(C_{T},\mu_{X})$ have expansion $F(X)=\sum_{\alpha^{-},\alpha^{+}%
}c_{\alpha^{-},\alpha^{+}}e_{(\alpha^{-},\alpha^{+})}(X)$, and let
$\mathcal{F}_{{t}}^{X}:=\sigma(X_{s}:0\leq s\leq t)$. Then for every
$t\in(0,T)$,
\begin{equation}
\mathbb{E}^{\mu_{X}}\bigl[F(X)\mid\mathcal{F}_{t}^{X}\bigr]=\frac{1}%
{\sqrt{\Lambda_{t}(X_{[0,t]})}}\sum_{\alpha^{-}}\Psi_{\alpha^{-}}%
^{-}\bigl(Z_{[0,t]}\bigr)\Bigl(\sum_{\alpha^{+}}c_{\alpha^{-},\alpha^{+}%
}\gamma_{\alpha^{+}}(t,X_{t})\Bigr)\qquad\mu_{X}\text{-a.s.}%
,\label{eq:cond_exp_formula}%
\end{equation}
where the future correction weights $\gamma_{\alpha^{+}}:(0,T)\times
I\rightarrow\mathbb{R}$ depend only on $(t,x)$ and are given by the standard
Brownian expectation
\begin{equation}
\gamma_{\alpha^{+}}(t,x):=\mathbb{E}^{\mathbb{Q}}\Biggl[\frac{\Psi_{\alpha
^{+}}^{+}\bigl(\Phi(x)+W_{[t,T]}-W_{t}\bigr)}{\sqrt{\Lambda_{t,T}%
\bigl(\Phi^{-1}(\Phi(x)+W_{[t,T]}-W_{t})\bigr)}}%
\Biggr],\label{eq:future_weights}%
\end{equation}
with $W$ denoting a standard Brownian motion under $\mathbb{Q}$.
\end{theorem}

\begin{proof}
By the Kallianpur--Striebel (Bayes) formula \cite{KallianpurStriebel1968} for
the equivalent measure change $\frac{\mathrm{d}\mu_{X}}{\mathrm{d}\mathbb{Q}%
}=\Lambda_{T}(X)^{-1}=\Lambda_{t}(X_{[0,t]})^{-1}\Lambda_{t,T}(X_{[t,T]}%
)^{-1}$, we have
\[
\mathbb{E}^{\mu_{X}}\bigl[F(X)\mid\mathcal{F}_{t}^{X}\bigr]=\frac
{\mathbb{E}^{\mathbb{Q}}\bigl[F(X)\Lambda_{T}(X)^{-1}\mid\mathcal{F}_{t}%
^{X}\bigr]}{\mathbb{E}^{\mathbb{Q}}\bigl[\Lambda_{T}(X)^{-1}\mid
\mathcal{F}_{t}^{X}\bigr]}.
\]
Since $\Lambda_{s}(X)^{-1}$ is a $\mathbb{Q}$-martingale, $\mathbb{E}%
^{\mathbb{Q}}[\Lambda_{t,T}(X_{[t,T]})^{-1}\mid\mathcal{F}_{{t}}^{X}]=1$, so
the denominator equals $\Lambda_{t}(X_{[0,t]})^{-1}$. Substituting the
expansion of $F(X)$ into the numerator, pulling the $\mathcal{F}_{{t}}^{X}%
$-measurable factors $\Lambda_{t}(X_{[0,t]})^{-1/2}\Psi_{\alpha^{-}}%
^{-}(Z_{[0,t]})$ outside the conditional expectation, and applying the strong
Markov property of the $\mathbb{Q}$-Brownian motion $Z_{s}=\Phi(X_{s})$ at
time $t$ yields \eqref{eq:cond_exp_formula}--\eqref{eq:future_weights}.
\end{proof}

\begin{remark}
[Offline--Online Computational Architecture]Theorem~\ref{thm:cond_exp}
separates model calibration from real-time path evaluation:

\begin{enumerate}
\item \emph{Offline stage:} Compute the Fourier--Hermite coefficients
\[
c_{\alpha^{-},\alpha^{+}}=\mathbb{E}^{\mu_{X}}\bigl[F(X)e_{(\alpha^{-}%
,\alpha^{+})}(X)\bigr]
\]
from historical or simulated diffusion paths, and tabulate the one-dimensional
state functions $x\mapsto\gamma_{\alpha^{+}}(t,x)$ against a standard Brownian
motion via \eqref{eq:future_weights}.

\item \emph{Online stage:} Upon observing a realized trajectory $X_{[0,t]}$ up
to time $t$, evaluate the past Hermite modes $\Psi_{\alpha^{-}}^{-}%
(Z_{[0,t]})$ and the weight $\Lambda_{t}(X_{[0,t]})^{-1/2}$ via deterministic
Riemann quadrature, and sum \eqref{eq:cond_exp_formula} without running nested
Monte Carlo simulations.
\end{enumerate}
\end{remark}

\begin{remark}
[Applications to Mathematical Finance and Path-Dependent Option Pricing]%
\label{rem:finance} The absence of an auxiliary driving Brownian motion in
Theorems~\ref{thm:canonical_basis} and \ref{thm:cond_exp} is particularly
advantageous in mathematical finance, where asset prices ${S_{t}}$ are
observed directly while the Wiener source of randomness $W_{t}$ is latent:

\begin{enumerate}
\item \emph{Valuation of Path-Dependent Derivatives without Noise Filtering:}
For contingent claims whose payoff $F(S_{[0,T]})\in L^{2}(C_{T},\mu_{S})$
depends on the entire trajectory---such as Asian options ($F(S)=(\frac{1}%
{T}\int_{0}^{T}S_{u}\mathrm{d}u-K)^{+}$), lookback options, or barrier
contracts---Theorem~\ref{thm:cond_exp} provides the exact arbitrage-free
conditional expectation $\mathbb{E}^{\mu_{S}}[e^{-r(T-t)}F(S)\mid
\mathcal{F}{t}^{S}]$ directly from the observed historical price path
$S{[0,t]}$, bypassing the ill-posed inverse step of reconstructing or
filtering the unobservable Brownian increments $\mathrm{d}W_{s}$.

\item \emph{Direct Estimation under the Risk-Neutral Measure from
Physical-Measure Trajectories:} Suppose empirical paths $S^{(1)},\dots
,S^{(M)}$ are observed under the physical (historical) probability measure
$\mu_{S}^{\mathrm{phys}}$ governed by
\[
\mathrm{d}S_{t}=b^{\mathrm{phys}}(S_{t})\mathrm{d}t+\sigma(S_{t}%
)\mathrm{d}W_{t}^{\mathrm{phys}},
\]
whereas derivative pricing requires expectations under the equivalent
risk-neutral measure $\mu_{S}^{\mathrm{rn}}$ with drift $b^{\mathrm{rn}%
}(x)=rx$ (for constant risk-free rate $r$). Since both measures share the same
diffusion coefficient $\sigma(x)$ and hence the same Lamperti coordinate
$Z_{t}=\Phi(S_{t})$, their Radon--Nikodym derivative is given explicitly in
pathwise form by%
\[
\frac{\mathrm{d}\mu_{S}^{\mathrm{rn}}}{\mathrm{d}\mu_{S}^{\mathrm{phys}}%
}(S)=\frac{\Lambda_{T}^{\mathrm{phys}}(S)}{\Lambda_{T}^{\mathrm{rn}}(S)}=
\]%
\[
\exp\Bigl(\int_{y_{0}}^{S_{T}}\frac{b^{\mathrm{rn}}(u)-b^{\mathrm{phys}}%
(u)}{\sigma^{2}(u)}\mathrm{d}u-\int_{0}^{T}\bigl(U^{\mathrm{rn}}%
(S_{s})-U^{\mathrm{phys}}(S_{s})\bigr)\mathrm{d}s\Bigr),
\]
where $(V^{\mathrm{phys}},U^{\mathrm{phys}})$ and $(V^{\mathrm{rn}%
},U^{\mathrm{rn}})$ are defined via (\ref{W1})(\ref{W2}). Consequently, the
risk-neutral Fourier--Hermite expansion coefficients $c_{\alpha}^{\mathrm{rn}%
}=\mathbb{E}^{\mu_{S}^{\mathrm{rn}}}[F(S)e_{\alpha}^{\mathrm{rn}}(S)]$ can be
estimated directly from physical-measure historical paths via the unbiased
empirical average
\[
c_{\alpha}^{\mathrm{rn}}=\frac{1}{M}\sum_{m=1}^{M}F\bigl(S^{(m)}%
\bigr)e_{\alpha}^{\mathrm{rn}}\bigl(S^{(m)}\bigr)\frac{\Lambda_{T}%
^{\mathrm{phys}}\bigl(S^{(m)}\bigr)}{\Lambda_{T}^{\mathrm{rn}}\bigl(S^{(m)}%
\bigr)},
\]
requiring only Riemann quadrature along each observed trajectory.
\end{enumerate}
\end{remark}

\begin{remark}
\medskip\noindent\textbf{Remark (Broader Structural Applications: Behavioral
Filtering and Regime-Change Detection).} \label{rem:broader_apps} Beyond
financial engineering, the interplay between the inverse characterization in
Theorem~\ref{thm:char} and the Wiener-free pathwise representation in
Theorems~\ref{thm:canonical_basis}--\ref{thm:cond_exp} suggests two natural
structural applications to empirical trajectory analysis:
\end{remark}

\begin{enumerate}
\item \emph{Separation of Intrinsic Dynamics from Adaptive Control (Behavioral
Modeling):} Consider a system whose observed state $X_{t}$ evolves under a
superposition of an invariant intrinsic diffusion generator $\mathcal{L}%
_{0}=b_{0}(x)\partial_{x}+\frac{1}{2}\sigma_{0}^{2}(x)\partial_{xx}$
(representing baseline temperament or endogenous drive) and an adaptive
regulatory drift $u_{\mathrm{reg}}(t,X_{[0,t]})\,\mathrm{d}t$ (representing
cognitive or feedback control). By Girsanov's theorem, the regulatory drift
alters the path measure from $\mu_{0}$ to $\mu_{\mathrm{obs}}$ without
changing the diffusion coefficient $\sigma_{0}(x)$ or the Lamperti coordinate
$\Phi(x)=\int_{y_{0}}^{x}\sigma_{0}(u)^{-1}\,\mathrm{d}u$. Consequently, once
the regulatory policy $u_{\mathrm{reg}}$ is specified, the pathwise
Radon--Nikodym factor $\Lambda_{T}^{\mathrm{obs}}(X)/\Lambda_{T}^{0}(X)$
filters out the adaptive layer via Riemann quadrature, allowing
Conditions~(1)--(5) of Theorem~\ref{thm:char} to serve as a diagnostic test
for whether the underlying endogenous dynamics is genuinely autonomous and
Markovian (as opposed to exhibiting non-Markovian memory effects such as
unresolved trauma, which violate Condition~(2)).

\item \emph{Detection of Structural Generator Shifts in Historical Series:} In
quantitative history and cliodynamics, long-run institutional or political
trajectories $X_{[0,T]}$ are governed by an autonomous generator
$\mathcal{L}_{1}$ so long as the ruling elite or institutional regime remains
invariant. A fundamental regime transition at an unknown change-point $\tau
\in(0,T)$ (such as dynastic extinction or loss of political agency)
corresponds to a switch $\mathcal{L}_{1}\rightarrow\mathcal{L}_{2}$ or a loss
of autonomy. In our framework, such transitions manifest as a violation of the
time-homogeneity test in Condition~(3) across epochs $t_{1}<\tau<t_{2}$ and
can be localized directly from observed historical paths via a structural
break in the incremental Girsanov--Lamperti weights $\Lambda_{\tau,T}%
(X_{[\tau,T]})$ on the orthogonal splitting $L^{2}([0,T])=L^{2}([0,\tau
])\oplus L^{2}([\tau,T])$.
\end{enumerate}

\section{Part III: Explicit Example --- The Hyperbolic Diffusion}

\label{sec:part3}

\begin{example}
[Hyperbolic Diffusion]\label{ex:hyperbolic} Consider the autonomous nonlinear
It\^{o}'s diffusion on $I=\mathbb{R}$ with linear growth coefficients:
\begin{equation}
\mathrm{d}X_{t}=aX_{t}\mathrm{d}t+\sqrt{1+X_{t}^{2}}\mathrm{d}W_{t},\qquad
X_{0}=y_{0}\in\mathbb{R},\quad a\in\mathbb{R}.\label{eq:hyperbolic_sde}%
\end{equation}
Here $b(x)=ax$ and $\sigma(x)=\sqrt{1+x^{2}}\geq1$, so global ellipticity,
global Lipschitz continuity, and linear growth hold unconditionally for all
$a\in\mathbb{R}$. \medskip\noindent\textbf{1. Lamperti Transformation and
Girsanov Drift.} Integrating $\sigma^{-1}(u)=(1+u^{2})^{-1/2}$ from $y_{0}$
yields the bijection $\Phi:\mathbb{R}\rightarrow\mathbb{R}$:
\begin{equation}
\Phi(x)=\mathrm{arsinh}(x)-\mathrm{arsinh}(y_{0}),\qquad\Phi^{-1}%
(z)=\sinh\bigl(z+\mathrm{arsinh}(y_{0})\bigr).\label{F}%
\end{equation}
Since $\sigma^{\prime}(x)=\frac{x}{\sqrt{1+x^{2}}}$, the transformed drift is%
\[
\beta(z)=\left.  \Bigl(\frac{ax}{\sqrt{1+x^{2}}}-\frac{x}{2\sqrt{1+x^{2}}%
}\Bigr)\right\vert _{{x=\Phi^{-1}(z)}}%
\]%
\[
=\Bigl(a-\frac{1}{2}\Bigr)\tanh\bigl(z+\mathrm{arsinh}(y_{0})\bigr).
\]
Because $|\beta(z)|\leq|a-\frac{1}{2}|<\infty$ is globally bounded, Novikov's
condition
\[
\mathbb{E}^{\mathbb{P}}\Bigl[\exp\Bigl(\frac{1}{2}\int_{0}^{T}\beta^{2}%
(Z_{s})\mathrm{d}s\Bigr)\Bigr]\leq\exp\Bigl(\frac{1}{2}\Bigl(a-\frac{1}%
{2}\Bigr)^{2}T\Bigr)<\infty
\]
holds for every $a\in\mathbb{R}$ and $T>0$. \medskip\noindent\textbf{2.
Boundary and Kac Potentials.} Evaluating (\ref{W1}) and (\ref{W2}) explicitly
gives%
\[
V(x)=\int_{y_{0}}^{x}\frac{au}{1+u^{2}}\mathrm{d}u-\frac{1}{4}\ln\frac
{1+x^{2}}{1+y_{0}^{2}}=\frac{2a-1}{4}\ln\Bigl(\frac{1+x^{2}}{1+y_{0}^{2}%
}\Bigr),\
\]%
\[
U(x)=\frac{1}{2}\Bigl(a-\frac{1}{2}\Bigr)^{2}\frac{x^{2}}{1+x^{2}}+\frac
{\sqrt{1+x^{2}}}{2}\Bigl(a-\frac{1}{2}\Bigr)\frac{1}{(1+x^{2})^{3/2}}%
\ =\frac{(2a-1)^{2}}{8}-\frac{(2a-1)(2a-3)}{8(1+x^{2})}.
\]
\medskip\noindent\textbf{3. Explicit Canonical Orthonormal Basis $e_{\alpha
}(\omega)$.} Collecting the terms gives the complete orthonormal basis of
$L^{2}(C([0,T]),\mu_{X})$ given explicitly for $\alpha\in\mathcal{I}$ by%
\[
e_{\alpha}(\omega)=\Bigl(\frac{1+\omega_{T}^{2}}{1+y_{0}^{2}}%
\Bigr)^{-(2a-1)/8}\exp\Biggl(\frac{(2a-1)^{2}}{16}T-\frac{(2a-1)(2a-3)}%
{16}\int_{0}^{T}\frac{\mathrm{d}s}{1+\omega_{s}^{2}}\Biggr)\
\]%
\[
\times\prod_{k:,\alpha_{k}>0}\frac{1}{\sqrt{\alpha_{k}!}}H_{\alpha_{k}%
}\Bigl(h_{k}(T)\bigl(\mathrm{arsinh}(\omega_{T})-\mathrm{arsinh}%
(y_{0})\bigr)-\int_{0}^{T}\bigl(\mathrm{arsinh}(\omega_{s})-\mathrm{arsinh}%
(y_{0})\bigr)h_{k}^{\prime}(s)\mathrm{d}s\Bigr).
\]
\medskip\noindent\textbf{4. Special Parameter Regimes and Future Weights
$\gamma_{\alpha^{+}}(t,x)$.}

\begin{itemize}
\item \emph{Stratonovich Balance ($a=\frac{1}{2}$):} Equation
\eqref{eq:hyperbolic_sde} coincides with the Stratonovich SDE $\mathrm{d}%
X_{t}=\sqrt{1+X_{t}^{2}}\circ\mathrm{d}W_{t}$. Both potentials vanish
identically ($V(x)\equiv0$, $U(x)\equiv0$), so $\Lambda_{T}\equiv1$ and
$\mu_{X}$ is the exact pushforward of Wiener measure under $\Phi^{-1}$.
Consequently, $\gamma_{\alpha^{+}}(t,x)=\delta_{\alpha^{+},0}$, and the
conditional expectation \eqref{eq:cond_exp_formula} reduces to pure truncation
of the past modes:
\[
\mathbb{E}^{\mu_{X}}\bigl[F(X)\mid\mathcal{F}_{t}^{X}\bigr]=\sum_{{\alpha^{-}%
}}c_{\alpha^{-},0}\Psi_{\alpha^{-}}^{-}\bigl(\mathrm{arsinh}(X_{[0,t]}%
)-\mathrm{arsinh}(y_{0})\bigr).
\]

\item \emph{Constant Kac Potential ($a=\frac{3}{2}$):} The integral potential
becomes spatially constant, $U(x)\equiv\frac{1}{2}$, while $V(x)=\frac{1}%
{2}\ln\bigl(\frac{1+x^{2}}{1+y_{0}^{2}}\bigr)$. The incremental Girsanov
factor depends only on the terminal endpoint $X_{T}$ and current state $X_{t}%
$: $\Lambda_{t,T}(X_{[t,T]})=e^{\frac{1}{2}(T-t)}\sqrt{\frac{1+X_{t}^{2}%
}{1+X_{T}^{2}}}$. Hence the future correction weights
\eqref{eq:future_weights} reduce to a single Gaussian integral (with $\xi
\sim\mathcal{N}(0,1)$ when $\alpha^{+}=0$):
\[
\gamma_{0}(t,x)=e^{-(T-t)/4}(1+x^{2})^{-1/4}\mathbb{E}\Bigl[\cosh
^{1/2}\bigl(\mathrm{arsinh}(x)+\sqrt{T-t}\xi\bigr)\Bigr].
\]

\item \emph{Contraction-Algebra Moments and Non-Carleman Regime:} For general
$a\in\mathbb{R}$, $X_{t}$ exhibits log-normal tail growth ($\mathbb{E}%
[|X_{t}|^{2k}]\sim C_{t}e^{c_{t}k^{2}}$), violating Carleman's moment
condition while satisfying Condition~(1) of Theorem~\ref{thm:char}. Thus the
unitary group $U_{t}(\xi)=\exp_{\star}(\mathrm{i}\xi X_{t})$ is indispensable
for establishing Markovianity in the contraction algebra $(\mathcal{A}%
_{t},\star)$.
\end{itemize}
\end{example}

\section{Conclusions}

\label{sec:conclusions} We have established a unified forward--inverse
framework connecting homogeneous Wiener chaos expansions with path-space
harmonic analysis for one-dimensional autonomous It\^{o}'s diffusions. In
Part~I, formulating the inverse problem inside the Wiener--It\^{o} contraction
algebra $(\mathcal{A}_{t},\star)$ via the unitary group $U_{t}(\xi
)=\exp_{\star}(\mathrm{i}\xi X_{t})$ yields necessary and sufficient
conditions guaranteeing that a prescribed family of chaos kernels generates a
unique strong solution and a continuous Kunita flow of homeomorphisms,
bypassing Carleman's moment indeterminacy barrier while reducing transparently
to Hankel determinant conditions and Heine orthogonal polynomials whenever
Carleman's condition holds. In Part~II, combining the Lamperti diffeomorphism
with an It\^{o}'s elimination of the stochastic integral in the Girsanov
density produces an explicit, Wiener-process-free orthonormal basis
${e_{\alpha}(\omega)}$ on $L^{2}(C([0,T]),\mu_{X})$ expressed purely through
Riemann integrals of the observed trajectory, together with a
Kallianpur--Striebel conditional expectation decomposition tailored for
offline--online computation and empirical derivative pricing. Several natural
extensions merit further investigation:

\begin{enumerate}
\item \emph{Multidimensional Diffusions:} Extending the contraction-algebra
characterization and path-space basis construction to $\mathbb{R}^{d}$-valued
diffusions, where the Lamperti reduction requires flatness of the diffusion
metric ($\sigma^{-1}$ closedness) and general non-flat metrics require
stochastic parallel transport or heat-kernel parametrix expansions.

\item \emph{Time-Inhomogeneous and Jump-Diffusion Models:} Relaxing
Condition~(3) to characterize time-inhomogeneous coefficients $(b(t,x),\sigma
(t,x))$ and incorporating compensated Poisson random measures via chaotic
expansions on Wiener--Poisson space.

\item \emph{Statistical Estimation and High-Frequency Convergence:} Analyzing
discretization error bounds and convergence rates when replacing
continuous-time Riemann integrals in $e_{\alpha}(\omega)$ by discrete
high-frequency observations ${X_{t_{i}}}_{i=0}^{N}$.

\item \emph{Path-Dependent and Functional Stochastic Differential Equations:}
Extending the inverse problem in Part~I to functional SDEs with memory,
$\mathrm{d}X_{t}=b(X_{[0,t]})\,\mathrm{d}t+g(X_{[0,t]})\,\mathrm{d}W_{t}$, by
replacing the one-parameter unitary group $U_{t}(\xi)=\exp_{\star}%
(\mathrm{i}\xi X_{t})$ ($\xi\in\mathbb{R}$) with the infinite-dimensional
abelian unitary group indexed by test functions $\eta\in C_{c}^{\infty
}([0,t])$,
\[
U_{t}[\eta]:=\exp_{\star}\Bigl(\mathrm{i}\int_{0}^{t}\eta(s)X_{s}%
\,\mathrm{d}s\Bigr),
\]
whose linear span generates $L^{2}(\Omega,\mathcal{F}_{t}^{X})$, combined with
functional Dupire derivatives to characterize pathwise Lipschitz regularity.
\end{enumerate}

\textbf{Declaration of Generative AI Use. }During the preparation of this
manuscript, the author used a generative AI assistant solely for language
polishing, verification of mathematical notation consistency, and LaTex
formatting. All mathematical concepts, theorem formulation, proofs, and
analytical results are entirely the original work of the author, who has
reviewed and verified the final text and takes full responsibility for the
content of the publication.

\textbf{Declaration 1: }I declare that the author has no competing interests
as defined by Springer, or other interests that might be perceived to
influence the results and/or discussion reported in this paper (conflict of
interest statement).

\textbf{Declaration 2: }This manuscript does not use any data (data
availability statement).

\textbf{Declaration 3: }this manuscript does not report data generation or
analysis (data generation statement).

\begin{quote}
\textbf{Additional information}
\end{quote}

Email address: kenabt@gmail.com

Affiliation: retired

\end{document}